\documentclass[reqno,12pt]{amsart}
\usepackage{amsmath,amssymb,amsthm}
\usepackage{float}
\usepackage{booktabs}
\usepackage{tabularx}
\usepackage{array}
\usepackage{geometry}
\usepackage{tabularx}
\usepackage[dvipsnames]{xcolor}
\usepackage[
         breaklinks=true,
		colorlinks=true,
		linkcolor=blue,
		citecolor=ForestGreen,
		urlcolor=cyan
		]{hyperref}
\usepackage{mathtools}\usepackage{soul}

\usepackage{subfigure}\usepackage{tikz}

\newtheorem{theorem}{Theorem}[section]
\newtheorem{lemma}[theorem]{Lemma}
\newtheorem{proposition}[theorem]{Proposition}
\newtheorem{remark}[theorem]{Remark}
\newtheorem{corollary}[theorem]{Corollary}

\theoremstyle{definition}
\newtheorem{definition}[theorem]{Definition}

\theoremstyle{definition}

\theoremstyle{remark}

\theoremstyle{remark}
\numberwithin{equation}{section}

\newcommand{\C}{{\mathbb C}}
\newcommand{\N}{{\mathbb N}}

\newcommand{\R}{{\mathbb R}}

\newcommand{\la}{{\mathcal L}_a}
\definecolor{blu}{rgb}{0,0,1}

\newcommand{\F}{\mathcal{F}}

\newcommand{\qtq}[1]{\quad\text{#1}\quad}
\newcommand{\rd}{{\mathbb R}^d}

\newcommand{\re}{{\rm{Re}}}
\newcommand{\im}{{\rm{Im}}}

\allowdisplaybreaks

\title[] {On dynamics of non-gauge invariant   NLS\\ with inverse square potential}

\author[D.  G.  Bhimani]{Divyang G. Bhimani}
\address{Department of Mathematics, Indian Institute of Science Education and Research Pune, Dr. Homi Bhabha Road, Pune 411008, India}
\email{divyang.bhimani@iiserpune.ac.in}

\author[S. Haque] {Saikatul Haque}
\address{Department of Mathematics, Indian Institute of Science Education and Research Tirupati, Andhra Pradesh 517619, India}
\email{saikatul@iisertirupati.ac.in}

\author[M. Ikeda]{Masahiro Ikeda}
\address{Graduate School of Information Science and Technology, The University of Osaka, 1-5 Yamadaoka, Suita, 565-0871, Osaka, Japan \& Center for Advanced Intelligence Project, RIKEN, 1-4-1 Nihonbashi, Chuo-ku, 103-0027, Tokyo, Japan.}
\email{ikeda@ist.osaka-u.ac.jp, masahiro.ikeda@a.riken.jp}
\begin{document}
\subjclass[2000]{}

\begin{abstract} We consider the nonlinear Schr\"odinger equation (NLS) with non gauge invariant nonlinearity
\[
(i\partial_t +\Delta-a|x|^{-2})u=\mu|u|^p\text{ in }[0,T_\lambda)\times\rd,\qquad u(0,\cdot)=\lambda f\text{ on }\rd
\]with $u$ being a unknown complex valued function, $a>-(d-2)^2/4$, $\mu\in\C\setminus\{0\}$, $\lambda\ge1$, $f$ is complex valued data function, $T_\lambda$ is the maximum time of existence of solution $u$. Our aim is mainly two fold:
\begin{itemize}
    \item a large data blow-up result in $H^s$-critical or $H^s$-subcritical case $p\le p_s:=1+4/(d-2s)$ for $s\in[0,1]$
    \item to prove non-existence local weak-solution for
(NLS) in the $H^s$-supercritical case $p>p_s$: there
exists an $f\in H^s$ such that if there exist $T > 0$ and a weak-solution $u$ to
(NLS) on $[0, T )$, then $\lambda=0$.  
\end{itemize}
\end{abstract}

\maketitle
\tableofcontents
\section{Introduction}
The nonlinear Schr\"odinger equation (NLS) is one of the fundamental models in the study of nonlinear dispersive partial differential equations. The qualitative behavior of its solutions, including local well-posedness, global existence, finite-time blow-up, and scattering, has been extensively investigated. A central feature in this theory is the structure of the nonlinear term, particularly the distinction between gauge-invariant and non-gauge-invariant nonlinearities. These two classes exhibit substantially different dynamical properties, especially concerning conservation laws and the existence of global solutions.

In this article, we prove a finite-time blowup result and non-existence of weak solution for  NLS  with inverse square potential and non-gauge invariant non-linearity of the following form:
\begin{equation}\label{0}
\begin{cases}
i\partial_tu-\la u=\mu |u|^p\\
u(0,\cdot)=\lambda f
\end{cases} \quad (t, x) \in \mathbb R \times \mathbb R^d, \  p>1
\end{equation}
where  $d\ge3,$  $\mu\in\C\setminus \{0\}$,  $f:\rd\to \C$, $\lambda\ge0$.  We consider $\mu \in \{ \pm 1\}$ where $\mu =1$ gives the  defocusing   case and $\mu =-1$ gives the focusing  case. The associated  Schr\"odinger operator $\la$  is the Friedrichs  extension of 
\[\la=-\Delta+ \tfrac{a}{|x|^2}, \quad a\ge-\left(\tfrac{d-2}{2}\right)^2=:a_*\]  which is   initially defined on $C_c^\infty(\rd\setminus\{0\})$, and subsequently extended as an self-adjoint operator in $L^2(\rd)$, see \cite{killip2018sobolev} for details. If a non-linearity $F$ satisfies 
$$F(e^{i\theta}z)=e^{i\theta}F(z) \quad \text{for all} \quad \theta\in\R, z \in \mathbb C, $$
we say $F$  is \textbf{\textit{gauge invariant}}. For example, the nonlinearity $F(z)= \mu |u|^p$ in \eqref{0} is non-gauge invariant.  A counterpart of \eqref{0} with  gauge invariant nonlinearity
\begin{equation}\label{giNLS}
i\partial_tu-\la u=\mu |u|^{p-1}u
\end{equation}
has been extensively studied in the literature, see \cite{burq2003strichartz, Lu2018intcrSct, zheng2018focusing, Killip17Sc}. On the other hand, Eq.~\eqref{0} has also been studied extensively only for the case  $a=0$ i.e.~ without external potential, see \cite{ikeda2013small}.  To the best of authors knowledge, there is  no results available for \eqref{0} for $a\neq 0.$ The main purpose of this article is to  highlight that the dynamics of  \eqref{0} and \eqref{giNLS} are quite different locally as well as globally in time.

Solutions to \eqref{giNLS} conserves the  \textit{mass} and \textit{energy}, defined respectively by
\[ M(u(t)) = \int_{\mathbb R^d} |u(t,x)|^2 dx,\]
\[E_a(u(t))= \frac{1}{2} \int_{\mathbb R^d} |\nabla u(t,x)|^2 + \frac{a}{2|x|^2} + \frac{\mu}{p+1} |u(t,x)|^{p+1} dx;\]
 while it was proved in \cite{ikeda2015note} that Eq. \eqref{0} does not have the mass conservation law. We also mention that    \eqref{0}, i.e. NLS model  with non-gauge invariance appears in the   study of plasmas physics  and studying collisions within the three body
problem, see \cite{Jaquette2022Global} and the references therein.
On the other hand, both   \eqref{0}  and \eqref{giNLS} are  invariant under  the scaling
\[ u_{\gamma}(t,x):= \gamma^{\frac{2}{p-1}}  u( \gamma^2 t,\gamma x), \quad \gamma>0.\]
We recall  the homogeneous Sobolev space  norm  $ \|f\|_{\dot{H}^s}=\||\xi|^s\widehat f\|_{L^2}$ and 
\[ \|u_{\gamma}(0,\cdot)\|_{\dot{H}^{s}} =  \gamma^{ \frac{2}{p-1}- \frac{d-2s}{2}} \|u(0,\cdot)\|_{\dot{H}^{s}} \]
which  in turn determines the scaling critical index\begin{equation}\label{p_s}
    s=\ s_c:= \frac{d}{2}-\frac{2}{p-1} \quad \text{alternatively,} \, \,  p=p_s:= 1+ \frac{4}{d-2s}.
\end{equation}
We say  problems \eqref{0}, \eqref{giNLS} 
  are $ H^s(\rd)$
\begin{itemize}
    \item[--]subcritical  if  $1\leq p <p_s$
    \item[--] critical if $p=p_s$ (in particular,  mass-critical  if $s_c=0$ equivalently $p=1 + \frac{4}{d},$ and energy-critical if $s_c=1$ equivalently $p=1 + \frac{4}{d-2}$)
    \item[--] supercritical if $p> p_s$
    \item[--] inter-critical if $s_c\in (0,1)$  $(1+ \frac{4}{d}< p < 1+ \frac{4}{d-2})$
\end{itemize}

\begin{definition}\label{intdf}
\begin{enumerate}
\item (Strong $H^s-$solution) Let $f\in H^s(\rd)$. A function $u:[0,T)\times\rd\to\C$ is called  $H^s-$solution to \eqref{0} if 
 $$u\in C([0,T);H^s(\rd))
 $$
 and satisfies the  Duhamel formulation:
\begin{equation}\label{1}
u(t)=\lambda U_a(t)f-i\mu\int_0^tU_a(t-\tau)|u(\tau)|^pds
\end{equation}
where   $U_a(t)= e^{it\mathcal{L}_a}$ denotes the linear Schr\"odinger group associated to $\mathcal{L}_a$, see Section \ref{U_a}.  
\item\label{intdf2} (Weak solution) Let $f\in L_{loc}^1(\rd)$. We say $u$ is a weak solution to \eqref{0} on $[0,T)$ if $u\in L_{loc}^p([0,T)\times\rd)$ and
\begin{align}\label{w}
  &\int_{[0,T)\times\rd}u(-i\partial_t\psi-\la\psi)(t,x) dxdt \nonumber\\
  &=i\lambda\int_{\rd}f(x)\psi(0,x) dx+\mu\int_{[0,T)\times\rd}|u|^p\psi(t,x) dx dt  
\end{align}
for all $\psi\in C_c^2([0,T)\times\rd)$. 
Furthermore, if $T>0$ can be chosen arbitrarily large, we say $u$ is a global weak solution to \eqref{0}.   
\end{enumerate}   
\end{definition}
We refer to Proposition \ref{st-weak} for the relation between the  notion of these solutions.

\subsection{Results on  gauge invariance NLS}\label{hnls}
\subsubsection{Defousing case $\mu =1$}
In this case inter-critical  free  NLS \eqref{giNLS} with $a=0$, one has scattering in $H^1(\R^d)$ (see \cite{GinibreSca1985, Nakanishi1999}),  i.e.~for any $f\in H^1(\R^d)$  there exist a  global solution $u$ and unique $u_{\pm} \in H^1(\R^d)$ such that 
\[ \lim_{t \to \pm \infty} \|u(t)- e^{it\Delta}u_{\pm}\|_{H^1(\mathbb R^d)}=0.\]
On the other hand, for $a>- \frac{(d-2)^2}{4}$ and $d\geq 3$, Okazawa et al. \cite{OST-EECT}, proved  energy-subcritical \eqref{giNLS} is  locally well-posedness (LWP for short) in $H^1(\rd)$. In the inter-critical setting,  Zhang and Zheng \cite{zhang2014scattering} proved scattering in $H^1(\R^d)$ for 
\begin{equation*}
    \begin{cases}
        a\geq 0 & if \quad d=3\\
        a> a_{*}+  \left(\frac{2}{p-1+2} \right)^2 & if \quad d\geq 4.
    \end{cases}
\end{equation*}
That is, there exist  unique $u_{\pm} \in H^1(\R^d)$ so that 
\[ \lim_{t \to \pm \infty} \|u(t)- e^{-it\mathcal{L}_a}u_{\pm}\|_{H^1(\mathbb R^d)}=0.\]
Later, Lu, Miao and Murphy \cite{Lu2018intcrSct} extended these  result   to all $L^2-$supercritical, energy subcritical nonlinearities, with 
\begin{eqnarray}\label{scassu}
    \begin{cases}
    a>a_* &if  \  d=3,  \frac{7}{3}< p<3\\
    a > a_* + \left( \frac{d-2}{2} - \frac{1}{p-1} \right)^2 & if \  3 \leq d \leq 6, \ \max\{\frac{2}{d-2}, \frac{4}{d}\} +1 < p <1+ \frac{4}{d-2}.
\end{cases}
\end{eqnarray}
\begin{theorem}[\cite{Lu2018intcrSct}]
Assume that $\mu=1$ and that $(d, a, p)$ satisfy \eqref{scassu}.  Then for any $u_0\in H^1,$ the solution to \eqref{giNLS} with initial data $u_0$ is global and scatters.
\end{theorem}

\subsubsection{Focusing case $\mu=-1$} In this case, for inter critical free NLS, there exists a  global  non-scattering  solution, namely the  ground state soliton $u(t)= e^{it}Q_0,$ where $Q_0$ is unique positive, radial,  decaying solution to  
\[\Delta Q_0 -Q_0 + Q_0^{p}=0,\]
see \cite{Holmer}.  For $a\neq 0,$ one construct  a solution to the elliptic  problem
\[-\mathcal{L}_a Q_a -Q_a + |Q_a|^2 Q_a=0\]
and one defines the quantities
\[\mathcal{E}_a= M(Q_{a\wedge  0}) E_{a\wedge 0} (Q_{a\wedge 0}), \quad \mathcal{K}_a = \|Q_{a \wedge 0}\|_{L^2_x} \|Q_{a\wedge 0}\|_{\dot{H}^1}\]
where $a\wedge 0 = \min \{ a, 0 \}.$
\begin{theorem}[scattering/blowup dichotomy \cite{Killip17Sc}] Let $a>-\frac{1}{4}, p=3,$ and $d=3.$ Suppose $u_0 \in H^1 (\mathbb R^3)$ satisfies $M(u_0)E_a (u_0)< \mathcal{E}_a$ and let $u$ be the corresponding solution to \eqref{giNLS} with initial data $u_0$.
\begin{itemize}
    \item[-] If  $\|u_0\|_{L^2} \|u_0\|_{\dot{H}^1} > \mathcal{K}_a$ and $u_0$ is radial or $xu_0 \in L^2,$ then $u$ blowups in finite time in both directions
    \item[-] $\|u_0\|_{L^2} \|u_0\|_{\dot{H}^1} < \mathcal{K}_a$, then $u$ is global and scatters.
\end{itemize}    
\end{theorem}
See also 
\cite{killip2017energy, killip2017focusing, dinh2018global, zhang2014scattering}.
These works demonstrate the important role played by the inverse-square potential in the dispersive dynamics of nonlinear Schr\"odinger equations.

\subsection{Results on  non-gauge invariance NLS} 
We  note that ~\eqref{0} have  been studied extensively in the absence of an external potential. In particular, Ikeda and Wakasugi \cite{ikeda2013small} established small-data blow-up results, while Ikeda and Inui  \cite{ikeda2015some} obtained non-existence results in Sobolev spaces. See \cite{Inui2016Somenonexistence} for a semirelativistic NLS.
While for similar analysis on torus,  we refer to work by T. Oh \cite{Oh2012Bloup} and 
Fujiwara-Ozawa \cite{Fujiwara2017Lifespan}.

These results reveal that non-gauge-invariant nonlinearities can exhibit blow-up and non-existence phenomena that are substantially different from those of their gauge-invariant counterparts. However, the corresponding problem in the presence of an \textit{inverse-square potential} has not been adequately understood.

The main objective of this paper is to investigate how the inverse-square potential affects the local and global behavior of solutions to non-gauge-invariant NLS. In particular, we establish local well-posedness in Sobolev spaces and investigate finite-time blow-up and non-existence phenomena. Our analysis also demonstrates important differences between gauge-invariant (Section \ref{hnls}) and non-gauge-invariant nonlinearities.
\section{Statement of the main results}
\subsection{Local well-posedness in $H^s(\rd)$}
The lifespan $T$ of solution is defined  as
\begin{eqnarray*}
T(\lambda,f,s)&:=&\sup\{T>0:\text{there exists a unique } H^s-\text{solution }u\text { of }\eqref{0}\text{ on } [0, T )\}.
\end{eqnarray*}We simply write $T(\lambda)$ for $T(\lambda,f,s)$ if there is no confusion arises. 
We denote the closed ball centered at the origin with the radius $\varrho$ in $H^s(\rd)$ by\[
B_\varrho( H^s) := \{f \in H^s(\rd)  ; \|f\|_{H^s} \le \varrho\} .
\]  The Sobolev space  $W^{s,r}(\rd) \ (s\geq 0)$  is defined by  the norm
\[
\| f\|_{{W}^{s,r}}: = \|  ( -\Delta) ^{s/2}f\|_{L^r} +\|f\|_{L^r} .
\] Set \[\sigma=\sigma(a,d):= \tfrac{d-2}{2}- \sqrt{(\tfrac{d-2}{2})^2+a}.\]

\begin{proposition}\label{lwp}
Assume $d\ge3$, $a>a_*$, $0\le s\le1$ and $p_s$ be as in \eqref{p_s}.
Let $1\le p< p_s$, $\mu\in\C\setminus \{0\}$, $f\in H^s(\rd)$.  For $a_*<a<0$ we further assume  $p<\frac{d-2s-\sigma}{\sigma}$. Then the Cauchy prpblem \eqref{0} is locally well-posed in $H^s(\rd)$. More precisely, the following statements holds:\begin{enumerate}
    \item (Existence and uniqueness) For any $\varrho>0$, for any initial data $u(0,\cdot)\in B_\varrho (H^s)$, there exists $T=T_\varrho>0$ such that there exists a unique solution $u$ of \eqref{0} in
$C([0,T);{H}^s(\rd))\cap L_T^q({W}^{s,r}(\rd))$ where  
\begin{equation}\label{q-r}
    r=\tfrac{(p+1)d}{d+s(p-1)}, \qquad\tfrac{2}{q}=d(\tfrac{1}{2}-\tfrac{1}{r}).
\end{equation}
\item (Continuity of the flow map) The flow map $u(0,\cdot)\mapsto u$ from $B_\rho(H^s)$ to $L_T^q(L^r(\rd))$ is  Lipschitz continuous.
\item (Blow-up criterion) Either 
\[\ T(\lambda)=\infty\]
or
\[\ T(\lambda)<\infty \qtq{and}\lim_{t\nearrow T(\lambda)}\|u(t)\|_{H^s}=\infty.\]
\item (Life-span estimate) \label{LE}There exists constant $c=c(d,s,p,\|f\|_{H^s})>0$ such that\begin{align*}
    T(\lambda)\geq c\begin{cases}
        \lambda^{-1/\omega_0}&\text{if }\lambda\in(0,1]\\
        \lambda^{-1/\omega_s}&\text{if }\lambda\in(1,\infty)\\
    \end{cases}
\end{align*}where $\omega_s=\frac{1}{p-1}-\frac{d-2s}{4}$.    
\end{enumerate} 
\end{proposition}

\begin{remark}Proposition \ref{lwp} deserve several comments.\begin{enumerate}
   \item The case $a = 0$:
   \begin{itemize}
       \item[--]  for the subcase $s\in\{0,1$\}, Proposition \ref{lwp} recover \cite[Theorem 1.3]{ikeda2015some}. Moreover, it also holds true for dimension $d=1,2$. 
       \item[--] for  the subcase $s\in(0,1)$, a slide variant of Proposition \ref{lwp}  was proved in \cite[Theorem 1.3]{ikeda2015some}. There the uniqueness  was proved in a Besov based space whereas we proved the uniqueness in a Sobolev based space.
   \end{itemize}
    \item  The case $a\in(a_*,\infty)\setminus\{0\}$: This case is completely new  to the best of our knowledge for any $s\in[0,1]$. In the presence of potential, the restriction $d\ge3$ comes to make sense the linear propagator $U_a$ or more precisely the self adjoint realization $\la$ of $-\Delta+\frac{a}{|x|^2}$ in $L^2(\rd)$. 
    \item  The hypothesis  $p<\frac{d-2s-\sigma}{\sigma}$ in the case  $a_*<a<0$ comes to make sure we can compare the usual Homogeneous Sobolev norm $\|\cdot\|_{\dot{W}^{s,p}}$ with its adaptation $\|\cdot\|_{\dot{W}_a^{s,p}}$ associated with the inverse square potential $a/|x|^2$, see Lemma \ref{NormEq} and Corollary \ref{ut_as}.
    \item The lifespan estimate in part \eqref{LE} quantifies the dependence of the local existence time on the size of the initial data. In particular, it shows that the guaranteed lifespan decreases for large initial data and increases for small initial data. Thus, it provides a quantitative refinement of the local well-posedness result.
    \end{enumerate}
\end{remark}

\begin{remark}
     Proposition \ref{lwp} is also valid for gauge-invariance NLS \eqref{giNLS}. Similar results also hold if $H^s(\rd)$ is replaced by the homogeneous space $\dot{H}^s(\rd)$, see Theorem \ref{dot hs}. Note that focusing or de-focusing makes no difference in our analysis of existence of solution in Proposition \ref{lwp}.
\end{remark}

\subsection{Finite-time blow-up in the subcritical regime} In the next theorem we see that if $p>1+\frac{2}{d-2}$, there is data $f\in H^s(\rd)$ such that the local solution found in Proposition \ref{lwp}, cannot be extended to a global one, and one has finite time blow-up. Moreover we have a upper bound estimates for life-span of solution.

\begin{theorem}\label{blups}
Let $s\in[0,1]$, $d>4-2s$ and  $1+\frac{2}{d-2}<p < p_0$.
Assume that  initial data $f\in H^s (\R^d)$ satisfies\begin{eqnarray*}
-\re(\mu)\im (f) \qquad\text{or}\qquad \im(\mu)\re(f)\gtrsim|x|^{-\beta}\chi_{B_1}
\end{eqnarray*}  with $\beta<d/2-s$.
 Then
 \begin{enumerate}
     \item (Upper lifespan bound) there exists $c$ and $\lambda_0>0$ such that for $\lambda>\lambda_0$ one has 
 \[
 T(\lambda)\le c\lambda^{-1/\kappa}
 \] with $\kappa=\frac{1}{p-1}-\frac{\beta}{2}>0$;
 \item (Finite-time blow up) the norm of the solution $u$ to \eqref{0} blow up at $t=T(\lambda)$:
  \[   \lim_{t\uparrow T(\lambda)} \| u(t)\|_{H^s} = \infty.\ \] 
 \end{enumerate}
 \end{theorem}

\begin{remark}\label{r:nex} Theorem \ref{blups} deserves several comments.
\begin{enumerate}
\item There exists function $f$ satisfying hypothesis of Theorem \ref{blups}, see  \cite[\S 5]{ikeda2015some}.
    \item Since $\kappa>0$ in Theorem \ref{blups}, we may get $\lambda^{-1/\kappa}\to 0$ as $\lambda \to \infty$. Thus this tells us that the larger the initial data parameter \(\lambda\) becomes, the shorter the lifespan of the solution becomes.
    \item  Note that $s\in[0,1]$ and $d>4-2s$ imply $d\ge3$.  
    \item In the case $a=0$, the above result holds for all dimensions $d\in\N$, for all $s<\frac{d}{2}$ 
    and for all 
     $1<p<p_0$, recovering Theorem \cite[Theorem 1.5]{ikeda2015some}  
    \item The extra assumption $1+ \frac{2}{d-2}<p$ in the presence of potential is coming to incorporate the potential term, more precisely to make sure $a/|x|^2\in L^{p'}$ which ensures $u/|x|^2\in L_{loc}^1([0,T)\times\rd)$, see \eqref{9} in proof of Lemma \ref{k1}. 
    
\end{enumerate}
\end{remark}


\subsection{Non-existence of global weak solutions}
The preceding theorem establishes finite-time blow-up for sufficiently large initial data in the subcritical regime. We next consider a different question: whether a global weak solution can exist for initial data satisfying a suitable spatial decay away from origin. 
The following result establishes non-existence of global weak solutions provided 
the initial data does not decay too rapidly towards infinity. 


\begin{theorem}[]\label{mbup}
Let $ p >1+\frac{2}{d-2}$, $\mu \in \mathbb C \setminus \{ 0 \}$, $\lambda>0$
 and $f\in L_{loc}^1 (\mathbb R^d)$.  If the initial data $f$ satisfies
\begin{eqnarray}
-\re(\mu)\im (f)\qquad\text{or}\qquad \im(\mu)\re(f)\gtrsim|x|^{-\beta}\chi_{B_1^c}
\end{eqnarray} with $\beta\in(\frac{d}{2},\min(\frac{2}{p-1},d))$.
   Then \eqref{0} has no global weak solution.
\end{theorem}

\begin{remark}\begin{enumerate}
    \item The above result does not assume any criticality (sub or super) assumption on $p$. So it is applicable in critical or super-critical regime, which is not the case for Theorem \ref{blups}. 
    \item Theorem \ref{blups} requires data to have certain singularity at origin whereas this result requires the data  not to decay too rapidly near infinity. 
    \item  Case $a=0$
     holds for any $p>1$ extending 
     \cite[Theorem 2.2]{ikeda2015small}.
    \item There exists  $f\in L_{loc}^1(\rd)$ satisfying (2.2).
\end{enumerate}
\end{remark}

\subsection{Non-existence of local weak solutions in the supercritical regime}
In the next result, we find that in the super-critical regime, with $p>1+\frac{2}{d-2}$, for  data in $H^s(\rd), s<\frac{d}{2}$ with singularity at origin, not even nontrivial local solution exists.

\begin{theorem}[non-existence of local solution  for super-critical regime]\label{n:ex}
Let  $p>\max(p_s,1+\frac{2}{d-2})$, $s<d/2$ and $f\in H^s(\rd)$ satisfies 
 \begin{eqnarray*}
-\re(\mu)\im (f) \qquad\text{or}\qquad \im(\mu)\re(f)\gtrsim|x|^{-\beta}\chi_{B_1}
\end{eqnarray*}
with $\beta\in(\frac{2}{p-1},\min(d/2-s,d))$. Then \eqref{0} has no local weak solution. 
\end{theorem}

\begin{remark}
There exists function $f$ satisfying hypothesis of Theorem \ref{n:ex}, see  \cite[\S 5]{ikeda2015some}.
\end{remark}

\begin{remark}
    We have similar remarks  as in Remark \ref{r:nex}(2), (3) for Theorem \ref{n:ex}.
\end{remark}

\section{Preliminaries}
\noindent
\textbf{Notations.} The standard notation $A \lesssim B$ indicates  $A \le cB$ for some constant $c > 0$;  $A \gtrsim B$ indicates $B\lesssim A$; $A \simeq B$ means $A\lesssim B$ and $B \lesssim A$.
Let $I\subset \mathbb R$ be an interval and $X$ be a Banach space of functions. Then the norm of the space-time Lebesgue space $L^q(I, X)$ is defined by
$\|u\|_{L^q(I, X)}= \left(\int_{I} \|u(t)\|_{X}^q dt \right)^{1/q}$
and when $I=[0,T]$, $T>0$ we denote $L^q(I, X)$ by $L_T^q(X)$.  For  $p\in [1, \infty],$ its H\"older conjugate, denoted by $p'$,  is given by $\frac{1}{p}+ \frac{1}{p'}=1$. 
Let $k\in\N$ and $\Omega\subseteq\rd$ be open; by $C_c^k(\Omega)$, we mean set of all   functions on $\Omega$ with compact support that has continuous derivative of order up to $k$. Then $C_c^\infty(\Omega):=\cap_{k=1}^\infty C_c^k(\Omega)$.  Similarly one defines $C_c^k(I\times\Omega)$ and $C_c^\infty(I\times\Omega)$.
We define 
$\dot{W}^{s,p}_a(\rd)$   ($d\geq 3$, an integer)  as  the completion of $  C_c^\infty(\rd)$ with the norm $\|\cdot\| _{\dot{W}_a^{s,p}}$,
where
$$\| u\| _{\dot{W}_a^{s,p}} = \|  ( \la) ^{s/2}u\|_{L^p}  ,\ \ u\in C_c^\infty(\rd)$$
and 
$$\dot{H}_a^s(\rd)\ = \ \dot{W}_a^{s,2}(\rd)\quad\text{and}\quad \dot{W}^{s,p}(\rd)=\dot{W}_0^{s,p}(\rd).$$ 
We often use $\|\cdot\|_{\dot{H}^1},\|\cdot\|_{\dot{H}_a^1}$ for $\|\cdot\|_{\dot{H}^1(\rd)},\|\cdot\|_{\dot{H}_a^1(\rd)}$ respectively.  
The fractional derivative $D^\alpha u$ (or $|\nabla|^\alpha u$) of $u\in\mathcal{S}'(\rd)$ is defined as $\widehat{(- \Delta) ^{\alpha/2}u }$ i.e. $\F D^\alpha u=(2\pi)^\alpha|\xi|^\alpha\widehat{u}$ for $\alpha\in\R$.
Here $\mathcal{F}$ denotes the Fourier transform. 
Note that 
$$ \| u\| _{\dot{H}^1}^2 = \langle (- \Delta) ^{1/2}u, (- \Delta) ^{1/2}u\rangle=\langle - \Delta u, u\rangle= \|\nabla u \|^2$$ 
and 
$$ \| u\| _{\dot{H}_a^1}^2 = \langle ( \la) ^{1/2}u, ( \la) ^{1/2}u\rangle \ = \ \langle  \la u, u\rangle \ = \ \|\nabla u \|^2 \ -\ a\left\|{u}/{|x|}\right\|^2.$$ 
Therefore 
 using the
 Hardy's inequality ($d\ge3$)
\begin{equation*}\label{hardy}
\int_{\rd}|\nabla u(x)|^2dx\ \ge \ (\tfrac{d-2}{2})^2\int_{\rd}\tfrac{|u(x)|^2}{|x|^2}dx\ , \ u\in C_c^\infty(\rd)
\end{equation*} we have the following result:
\begin{lemma}
 The homogeneous spaces $\dot{H}^1(\rd)$ and $\dot{H}_a^1(\rd)$ are the same when $a>a_*$ and   $d\ge3$.
\end{lemma} 
\begin{lemma}[Theorem 1.2 in \cite{killip2018sobolev}]\label{NormEq} Let $d\geq 3$, $a>a_*$, $1<r<\infty$ and $0\le s<2$. Denote $$\sigma=\sigma(a,d):= \tfrac{d-2}{2}- \sqrt{(\tfrac{d-2}{2})^2+a}.$$Then \begin{enumerate}
    \item $\| (-\Delta)^{s/2}f\|_{L^r}\lesssim\| (\la)^{s/2}f\|_{L^r}$ \  if  \ $\frac{s+\sigma}{d}<\frac{1}{r}<\min(1,\frac{d-\sigma}{d})$.
    \item $\| (\la)^{s/2}f\|_{L^r}\lesssim\| (-\Delta)^{s/2}f\|_{L^r}$ \  if  \ $\max(\frac{s}{d},\frac{\sigma}{d})<\frac{1}{r}<\frac{d-\sigma}{d}$.
\end{enumerate}
   In particular for $r=2$ we have $$\| (-\Delta)^{s/2}f\|_{L^2}\sim\| (\la)^{s/2}f\|_{L^2}.$$
\end{lemma}

\begin{lemma}[Chain and Leibniz rules, Theorem~6.1 in \cite{CruzUribeNaibo} and Lemma~2.4 in \cite{AlouiTayachi}.]\label{chain}
Let $\sigma\in[0,1]$ and $1<p,p_j<\infty$, $1\le q,q_j\le\infty$ be such that
\[
\frac1p=\frac1{p_1}+\frac1{p_2}=\frac1{p_3}+\frac1{p_4},
\qquad
\frac1q=\frac1{q_1}+\frac1{q_2}=\frac1{q_3}+\frac1{q_4},
\]
and let $F\in C^1(\mathbb{C},\mathbb{C})$. Then
\begin{enumerate}
  \item[(i)] $\displaystyle
  \|(-\Delta)^{\sigma/2}(fg)\|_{L^{p,q}}
  \lesssim \|(-\Delta)^{\sigma/2}f\|_{L^{p_1,q_1}}\|g\|_{L^{p_2,q_2}}
  + \|f\|_{L^{p_3,q_3}}\|(-\Delta)^{\sigma/2}g\|_{L^{p_4,q_4}},$
  \item[(ii)] $\displaystyle
  \|(-\Delta)^{\sigma/2}F(f)\|_{L^{p,q}}
  \lesssim \|F'(f)\|_{L^{p_1,q_1}}\|(-\Delta)^{\sigma/2}f\|_{L^{p_2,q_2}}.$
\end{enumerate}

\end{lemma}

\begin{lemma}[Homogeneous Sobolev estimate]\label{lem:sobolev}
Let $d\ge1$, $1<p<\infty$, $0\le s<d/p$, and define $q$ by
\(
\frac1q=\frac1p-\frac sd .
\)
Then 
\[\|f\|_{L^q}\lesssim\|f\|_{\dot W^{s,p}}.
\]
\end{lemma}


%

\subsection{The Schr\"odinger  propagator $\{U_a(t)=e^{it\mathcal{L}_a}\}_{t\in\R}$} \label{U_a}
In this subsection we shall construct solution of the linear Schr\"odinger equation with inverse square potential i.e.
\begin{equation}\label{l0}
  i\partial_t u +\Delta u-\tfrac{a}{|x|^2}u=0,    
\end{equation}
with some given initial data $u(0,\cdot)$ at time $t=0$.
Let us 
define the operator $\la^0$ by $$\mathcal{D}(\la^0)=C_c^\infty(\rd\setminus\{0\}),\quad\la^0f=-\Delta f+\frac{a}{|x|^2}f.$$
For $a\ge a_*$, this operator has a self-adjoint extension  in $L^2(\rd)$  via Friedrichs Extension:

\begin{theorem}[Friedrichs Extension]\label{friedrichs}
Assume $a\ge a_*$. Then $\la^0$ defined above has a self-adjoint extension $\la$  on $L^2(\rd)$ satisfying $\langle\la f,f\rangle\geq0$ for all $f\in\mathcal D(\la)$.
\end{theorem}
Recall that a self-adjoint operator is associated to a group of unitary operator via Stone's result: 
\begin{theorem}[Stone]\label{stone}
Let $A$ be a densely defined linear operator on a Hilbert space $H$. Then $A$ is an infinitesimal generator of a $C_0$ group of unitary operators if and only if $iA$ is self-adjoint.
\end{theorem}
In view of Theorems \ref{friedrichs} and \ref{stone}, we conclude the following:
\begin{theorem}
There exists a group of unitary operators $\{U_a(t)\}_{t\in\R}$ in $L^2(\rd)$ such that the ODE  
\begin{equation}
\begin{cases}
iu_t-\la u=0 \quad\text{ in }L^2(\rd)\\
u(0)=u_0\quad\text{ in }\mathcal D(\la)
\end{cases}
\end{equation}
has a unique solution $u\in C(\R,L^2(\rd))$ given by $u(t)=U_{a}(t)u_0$. Moreover it satisfies $$\| u(t)\|_{L^2}=\| u_0\|_{L^2}\qquad\forall\ t\in\R.$$
\end{theorem}

The above result gives the existence of the linear Schrodinger propagator $\{U(t)\}_{t\in\R}$ for \eqref{l0}. Like in the case of the free case ($a=0$ case), we have the Strichartz estimates which provideds $L^qL^r-$estimates for solutions for `admissible $(q,r)$' which is defined below: 

\begin{definition} 
 A pair $(q,r)$ is 
called admissible if  $q\geq 2, r\geq 2$, $(q,r,d)\neq(\infty,2,2)$ and
\[\tfrac2q+\tfrac d r=\tfrac{d}{2}.\]
The set of all admissible pair is denoted by $\mathcal{A}$.
\end{definition}


Moreprcisely, these estimates control the $L^qL^r-$norm of solution of \eqref{l0} with respect to the initial data and the $L^qL^r-$norm of solution to the associated inhomogeneous equation with with respect to the source term.
\begin{theorem}[Strichartz estimates, Theorem 3 in \cite{burq2003strichartz}]\label{stri}
Let $d\ge3$ and $a>a_*$, and $(q,r), (\gamma,\rho)$ be admissible pairs. Then 
\begin{eqnarray}
\|U_a(t)f\|_{L^qL^r}&\lesssim&\|f\|_2\label{hs}\\
\left\|\int_0^tU_a(t-\tau)F(\tau)ds\right\|_{L^qL^r}&\lesssim&\|F\|_{L^{\gamma'}L^{\rho'}}\label{ihs}.
\end{eqnarray}
\end{theorem}

As a consequence of the above Strichartz estimate  and Lemma \ref{NormEq},
we have estimates of the fractional derivatives of the solution.  This will be useful to achieve solutions in Sobolev spaces $H^s(\rd)$.


\begin{corollary}\label{ut_as}
Let $d\geq 3$, $a>a_*$, $0\le s\le1$ and $(q,r),(\tilde{q},\tilde{r})$ are  admissible pairs satisfying \begin{equation}\label{c1}
    q>\tfrac{2}{1-s+\sqrt{a-a_*}}.
\end{equation}
Then 
\begin{enumerate}
    \item\label{ut_as1} $\|(-\Delta)^{s/2} U_a(t)f\|_{L^qL^r} \lesssim \|f\|_{\dot{H}^s},$
\item\label{ut_as2} $\left\|(-\Delta)^{s/2}   \int_0^t U_a(t-\tau)F(\tau,x) d\tau \right\|_{L^{q}L^r}\lesssim \|(-\Delta)^{s/2}  F\|_{L^{\tilde{q}'}L^{\tilde{r}'}}.$
\end{enumerate}
\end{corollary}
\begin{proof}
Since $r\ge\frac{1}{2}$, we have $\frac{1}{r}<\min(1,\frac{d-\sigma}{d})$. Using \eqref{c1} one has $\frac{s+\sigma}{d}<\frac{1}{r}.$  Thus by  Lemma \ref{NormEq}(1) we have  
\begin{align*}
    \|(-\Delta)^{s/2} U_a(t)f\|_{L^qL^r}\lesssim\|(\la)^{s/2} U_a(t)f\|_{L^qL^r}.
\end{align*}Then Theorem \ref{stri} implies \begin{align*}
    \|(\la)^{s/2} U_a(t)f\|_{L^qL^r}
    =\| U_a(t)(\la)^{s/2}f\|_{L^qL^r}
    \lesssim\| (\la)^{s/2}f\|_{L^2}.
\end{align*} By Lemma \ref{NormEq} again, \begin{align*}
    \| (\la)^{s/2}f\|_{L^2}\sim&\| (-\Delta)^{s/2}f\|_{L^2}=\|f\|_{\dot{H}^s}.
\end{align*} This  proves part \eqref{ut_as1}.
 Similarly part \eqref{ut_as2} follows without any further condition.   
\end{proof}

\subsection{ Nonlinear estimates}
Define \[
\mathcal{I}(u)(t)=\int_0^tU_a(t-\tau)|u(\tau)|^pd\tau.
\]
\begin{lemma}\label{smth}
Assume $d\ge3$, $a>a_*$, $0\le s\le1$ and $p\ge1$. 
    Let 
    $(q,r)$ and $(\gamma,\rho)$ be   admissible pairs with $q\ge p+1$. Then 
    \[
    \|\mathcal{I}(u)\|_{ L_T^\gamma(\dot W^{s,\rho})}\lesssim T^{1-\frac{p+1}{q}}\|u\|_{L_T^q(L^{\tilde{r}})}^p \text{ if }\gamma>\tfrac{2}{1-s+\sqrt{a-a_*}};
    \]
    \begin{align*}
       \|\mathcal{I}(u)-\mathcal{I}(v)\|_{ L_T^\gamma(L^{\rho})}
       &\lesssim T^{1-\frac{p+1}{q}}\big(\|u\|_{L_T^q(L^{\tilde{r}})}^{p-1}+\|v\|^{p-1}_{L_T^q(L^{\tilde{r}})}\big)\|u-v\|_{L_T^q(L^r)}
    \end{align*}where $\tilde{r}=\frac{rr'(p-1)}{r-r'}$.    
\end{lemma}
\begin{proof}
  By Corollary \ref{ut_as}(2),  for $\gamma>\frac{2}{1-s+\sqrt{a-a_*}},$ we have 
    \begin{align}\label{a1}
        \|\mathcal{I}(u)\|_{ L_T^\gamma(\dot W^{s,\rho})}= \|(-\Delta)^{s/2}\mathcal{I}(u)\|_{ L_T^\gamma( L^{\rho})}\lesssim\|(-\Delta)^{s/2} |u|^p \|_{L^{{q}'}L^{{r}'}}.
    \end{align}
    Note that \[\frac{1}{r'}=\frac{1}{r}+\frac{r-r'}{rr'}.\]
  Using fractional chain rule  Lemma \ref{chain} in space variable,  we obtain \begin{align}\label{a2}
    \|(-\Delta)^{s/2}|u|^{p}\|_{L^{r'}}\lesssim\|(-\Delta)^{s/2}u\|_{L^r}\|u^{p-1}\|_{L^{\frac{rr'}{r-r'}}}=\|u\|_{\dot{W}^{s,r}}\|u\|_{L^{\frac{rr'(p-1)}{r-r'}}}^{p-1}.
\end{align} Note that   $$\frac{1}{q'}=\frac{1}{(1-\frac{p+1}{q})^{-1}}+\frac{1}{q}+\frac{p-1}{q}.$$ 
By H\"older inequality in time, we have\begin{align*}
    \left\|1\ \|u\|_{\dot{W}^{s,r}}\|u\|_{L^{\frac{rr'(p-1)}{r-r'}}}^{p-1}\right\|_{L_T^{q'}}\le T^{1-\frac{p+1}{q}}\|u\|_{L_T^q(\dot{W}^{s,r})}\|u\|_{L_T^{q}(L^{\frac{rr'(p-1)}{r-r'}})}^{p-1}.
\end{align*}
Using this, \eqref{a1} and \eqref{a2}, we find
\begin{align*}
    \|\mathcal{I}(u)\|_{ L_T^\gamma(\dot W^{s,\rho})}\lesssim T^{1-\frac{p+1}{q}}\|u\|_{L_T^q(\dot{W}^{s,r})}\|u\|_{L_T^{q}(L^{\frac{rr'(p-1)}{r-r'}})}^{p-1}.
\end{align*} 
Similarly using the fact that $||z_1|^p-|z_2|^p|\le c(|z_1|^{p-1}+|z_2|^{p-1})|z_1-z_2|$ it follows that
\begin{eqnarray*}
\|\mathcal{I}(u)-\mathcal{I}(v)\|_{ L_T^\gamma(L^{\rho})}
&\lesssim&\||u|^p-|v|^p\|_{L^{{q}'}L^{{r}'}}\nonumber\\
&\leq&\||u|^{p-1}+|v|^{p-1}\|_{L_T^{\frac{qq'}{q-q'}}(L^{\frac{rr'}{r-r'}})}\|u-v\|_{L_T^q(L^r)}\\
&\lesssim& \big(\|u\|_{L_T^{\frac{qq'(p-1)}{q-q'}}(L^{\frac{rr'(p-1)}{r-r'}})}^{p-1}+\|v\|^{p-1}_{L_T^{\frac{qq'(p-1)}{q-q'}}(L^{\frac{rr'(p-1)}{r-r'}})}\big)\|u-v\|_{L_T^q(L^r)}\\
&\lesssim&T^{1-\frac{p+1}{q}}\big(\|u\|_{L_T^q(L^{\frac{rr'(p-1)}{r-r'}})}^{p-1}+\|v\|^{p-1}_{L_T^q(L^{\frac{rr'(p-1)}{r-r'}})}\big)\|u-v\|_{L_T^q(L^r)}\\
&\lesssim&T^{1-\frac{p+1}{q}}\left(\|u\|_{L_T^q(\dot{W}^{s,r})}^{p-1}+\|v\|_{L_T^q(\dot{W}^{s,r})}^{p-1}\right)\|u-v\|_{L_T^q(L^r)}.
\end{eqnarray*}This completes the proof. 
\end{proof}

\begin{corollary}\label{a6}
    Assume $d\ge3$, $a>a_*$, $0\le s\le1$ and $1\le p\le p_s$ and $$r=\frac{(p+1)d}{d+s(p-1)}, \quad \frac{2}{q}=d(\frac{1}{2}-\frac{1}{r}).$$
    Let 
    $(\gamma,\rho)$ be  an admissible pair. Then 
    \[
    \|\mathcal{I}(u)\|_{ L_T^\gamma(\dot W^{s,\rho})}\lesssim T^{\frac{d-2s}{4}(p_s-p)}\|u\|_{L_T^q(\dot{W}^{s,r})}^p \text{ if }\gamma>\tfrac{2}{1-s+\sqrt{a-a_*}};
    \]
    \begin{align*}
       \|\mathcal{I}(u)-\mathcal{I}(v)\|_{ L_T^\gamma(L^{\rho})}
       &\lesssim T^{\frac{d-2s}{4}(p_s-p)}\left(\|u\|_{L_T^q(\dot{W}^{s,r})}^{p-1}+\|v\|_{L_T^q(\dot{W}^{s,r})}^{p-1}\right)\|u-v\|_{L_T^q(L^r)}. 
    \end{align*}
\end{corollary}
\begin{proof}
Note that  \begin{align*}
    1-\tfrac{p+1}{q}&=1-\tfrac d 2 \left( \tfrac{p+1}{2} - \tfrac{s(p-1)+d}{d} \right)=\tfrac{d-2s}{4}(1+\tfrac{4}{d-2s}-p)=\tfrac{d-2s}{4}(p_s-p)\ge0
\end{align*} imply $q\ge p+1$.
So  for $(\gamma,\rho)\in\{(\infty,2),(q,r)\}$ 
using Corollary \ref{ut_as} and Lemma \ref{smth} we have 
\begin{align*}
\|\mathcal{J}(u)\|_{ L_T^\gamma(\dot{W}^{s,\rho})}&\lesssim\lambda\|f\|_{\dot{H}^s}+T^{\frac{d-2s}{4}(p_s-p)}\|u\|_{L_T^q(\dot{W}^{s,r})}\|u\|_{L_T^{q}(L^{\frac{rr'(p-1)}{r-r'}})}^{p-1}.
\end{align*}Since  $\frac{1}{r}=\frac{s}{d}+\frac{r-r'}{rr'(p-1)}$, by Sobolev embedding (Lemma \ref{lem:sobolev}) \begin{align*}
    \|u\|_{L_T^{q}(L^{\frac{rr'(p-1)}{r-r'}})}\lesssim \|u\|_{L_T^q(\dot{W}^{s,r})};
\end{align*}  for $(\gamma,\rho)\in\{(\infty,2),(q,r)\}$ we find
\begin{align*}
   \|\mathcal{J}(u)\|_{ L_T^\gamma(\dot{W}^{s,\rho})} &\le  c\lambda\|f\|_{\dot{H}^s}+cT^{\frac{d-2s}{4}(p_s-p)}\|u\|_{L_T^q(\dot{W}^{s,r})}.
\end{align*}
Similarly 
for  $(\gamma,\rho)\in\mathcal A$ from Lemma \ref{smth} we have 
\begin{align*}
\|\mathcal{J}(u)-\mathcal{J}(v)\|_{ L_T^\gamma(L^{\rho})}
&\le 
cT^{\frac{d-2s}{4}(p_s-p)}\left(\|u\|_{L_T^q(\dot{W}^{s,r})}^{p-1}+\|v\|_{L_T^q(\dot{W}^{s,r})}^{p-1}\right)\|u-v\|_{L_T^q(L^r)}
\end{align*}
\end{proof}
In the next section  will prove existence of solution via Banach contraction principle for which we need an appropriate complete metric space, which we describe in the next lemma. 
\begin{lemma}\label{lem:complete}  Let $1<q,r<\infty$, $s\in[0,1]$, $T,M>0$. 
Define
\[
X=\Big\{u\in L_T^\infty(\dot H^s(\mathbb{R}^d))\cap L_T^q(W^{s,r}(\mathbb{R}^d)):\
\|u\|_{L_T^\infty(\dot H^s)}\le M,\ \|u\|_{L_T^q(\dot W^{s,r})}\le M\Big\},
\]
equipped with the metric
\[
d(u,v)=\|u-v\|_{L_T^q(L^r)}.
\]
Then 
$(X,d)$ is a complete metric space.
\end{lemma}
\begin{proof}
     The argument is similar to the one in  \cite[\S4.5]{bhimani2023sharp}. We present here details for the convenience of the reader. Let $(u_n)$ be Cauchy  in $(X, d)$. Since $L_T^q(L^r)$ is complete,
$u_n\to u$ in $L_T^q(L^r)$ for some $u$. It remains to show $u\in X$.
Put $w_n=(-\Delta)^{s/2}u_n$. By definition of $X$,
\[
\|w_n\|_{L_T^\infty(L^2)}\le M,\qquad \|w_n\|_{L_T^q(L^r)}\le M .
\]
The space $L_T^q(L^r)$ is reflexive, and $L_T^\infty(L^2)=(L_T^1(L^2))^*$ with
separable predual. Hence, up to a subsequence, $w_n\rightharpoonup w$ 
in $L_T^q(L^r)$ and $w_n\overset{*}{\rightharpoonup} w$ in $L_T^\infty(L^2)$, with the same limit $w$.
We identify $w$: for $\varphi\in C_c^\infty((0,T)\times\mathbb{R}^d)$ we have
$(-\Delta)^{s/2}\varphi\in L^{r'}\cap L^2$ in the space variable, since it
decays like $|x|^{-d-s}$, and therefore
\[
\langle w,\varphi\rangle=\lim_n\langle w_n,\varphi\rangle=\lim_n\langle u_n,(-\Delta)^{s/2}\varphi\rangle
=\langle u,(-\Delta)^{s/2}\varphi\rangle ,
\]
that is, $w=(-\Delta)^{s/2}u$. By weak (weak-$*$) lower semicontinuity of
the norms,
\[
\|u\|_{L_T^\infty(\dot H^s)}\le\liminf_{n\to\infty}\|u_n\|_{L_T^\infty(\dot H^s)}\le M,
\qquad
\|u\|_{L_T^q(\dot W^{s,r})}\le\liminf_{n\to\infty}\|u_n\|_{L_T^q(\dot W^{s,r})}\le M .
\]
Also $u\in L_T^q(L^r)$, so $u\in L_T^q(W^{s,r})$. Hence $u\in X$ and
$d(u_n,u)\to0$ along the full sequence, because $(u_n)$ is Cauchy.

\end{proof}

\section{Local well-posedness 
}

In this section we prove Proposition~\ref{lwp} using  the estimates derived in the last section. We first give an auxiliary result providing local solution in the homogeneous  space $\dot{H}^s(\rd)$.

\begin{theorem}[$\dot{H}^s$-solution]\label{dot hs}
Assume $d\ge3$, $a>a_*$, $0\le s\le1$.
Let $1\le p< p_s:=1+\frac{4}{d-2s}$, $\mu\in\C\setminus \{0\}$, $f\in \dot{H}^s(\rd)$.  For $a_*<a<0$ we further assume $p<\frac{d-2s-\sigma}{\sigma}$. Then there exists a time $T=T(\lambda\|f\|_{\dot{H}^s})>0$ and a unique solution $$u\in C([0,T);\dot{H}^s(\rd))\cap L_T^q({W}^{s,r}(\rd))$$ of the integral equation \eqref{1}, where  $r:=\frac{(p+1)d}{d+s(p-1)}$, $\frac{2}{q}:=d(\frac{1}{2}-\frac{1}{r})$.
Moreover, $u\in L^\gamma([0,T); L^\rho(\rd))$ for any admissible pairs $(\gamma,\rho)$. 
\end{theorem}

\begin{proof}
Define $X=\{u\in L_T^\infty(\dot{H}^s(\rd))\cap L_T^q({W}^{s,r}(\rd)):
\|u\|_{\dot{H}^s},\|u\|_{L_T^q(\dot{W}^{s,r})}\le M \}$ (Lemma \ref{lem:complete}) and for $u,v\in X$ 
set
\[
d(u,v)=
\|u-v\|_{L_T^q(L^r)}
\]
and
\[
\mathcal{J}(u)(t)=\lambda U_a(t)f-i\mu\int_0^tU_a(t-\tau)|u(\tau)|^pd\tau.
\]
Note that $q>\frac{2}{1-s+\sqrt{a-a_*}}\Longleftrightarrow 1-s+\sqrt{a-a_*}>\frac2q=d(\frac{1}{2}-\frac{1}{r})=\frac{d}{2}-\frac{d+s(p-1)}{p+1}\Longleftrightarrow 1+\sqrt{a-a_*}>\frac{d}{2}-\frac {d-2s} {p+1}\Longleftrightarrow \frac {d-2s} {p+1}>\frac{d-2}{2}-\sqrt{a-a_*}=\sigma$ i.e. $$\frac {d-2s} {p+1}>\sigma.$$ Recall that if $a\ge0$ then $\sigma\le0$ and if $a_*<a<0$, then $\sigma>0$. Thus the above inequality always satisfied in the case $a\ge0$. In the case $a_*<a<0$, the above is equivalent with $p<\frac{d-2s}{\sigma}-1$ i.e. $$p<\frac{d-2s-\sigma}{\sigma}.$$
For $(\gamma,\rho)\in\{(\infty,2),(q,r)\}$ we find from Corollaries \ref{ut_as} and \ref{a6} that 
\begin{align*}
   \|\mathcal{J}(u)\|_{ L_T^\gamma(\dot{W}^{s,\rho})} &\le  c\lambda\|f\|_{\dot{H}^s}+cT^{\frac{d-2s}{4}(p_s-p)}\|u\|_{L_T^q(\dot{W}^{s,r})}^p.
\end{align*}
Also 
for  $(\gamma,\rho)\in\mathcal A$, from Corollary \ref{a6} we have 
\begin{align*}
\|\mathcal{J}(u)-\mathcal{J}(v)\|_{ L_T^\gamma(L^{\rho})}
&\le 
cT^{\frac{d-2s}{4}(p_s-p)}\left(\|u\|_{L_T^q(\dot{W}^{s,r})}^{p-1}+\|v\|_{L_T^q(\dot{W}^{s,r})}^{p-1}\right)\|u-v\|_{L_T^q(L^r)}.
\end{align*}
Setting $M=2c\lambda\|f\|_{\dot {H}^s}$ and taking $T>0$  so that $cT^{\frac{d-2s}{4}(p_s-p)}M^{p-1}=\frac{1}{4}$ we get for $(\gamma,\rho)\in\{(\infty,2),(q,r)\}$ \begin{equation}\label{e1}
    \|\mathcal{J}(u)\|_{ L_T^\gamma(\dot{W}^{s,\rho})}\le M 
\end{equation} and for $(\gamma,\rho)\in\mathcal A$ 
\begin{equation}\label{e0}
\|\mathcal{J}(u)-\mathcal{J}(v)\|_{ L_T^\gamma(L^{\rho})}\le\frac{1}{2}\|u-v\|_{L_T^q(L^r)}.
\end{equation}It follows from \eqref{e1} and \eqref{e0} that $u\in X\Longrightarrow\mathcal{J}(u)\in X$ and \eqref{e0} implies  
$\mathcal{J}$ is a contraction in $X$ and hence 
$\mathcal{J}$ has a fixed point say $u$ in $X$.
The moreover part follows from \eqref{e0} by putting $v=0$ and the fact that $\mathcal{J}(u)=u$. 
Since 
$\mathcal{J}(u)=u$, taking  $v=0$ in \eqref{e0}, we get  $u\in L^\gamma([0,T); L^\rho(\rd))$ for any admissible pairs $(\gamma,\rho).$
\end{proof}

Next we prove the following providing local solution in   ${H}^s(\rd)$ which will be the backbone to prove Proposition \ref{lwp}.

\begin{theorem}[${H}^s$-solution]\label{hs exi}
Assume $d\ge3$, $a>a_*$, $0\le s\le1$.
Let $1\le p< p_s:=1+\frac{4}{d-2s}$, $\mu\in\C\setminus \{0\}$, $f\in H^s(\rd)$.  For $a_*<a<0$ we further assume  $p<\frac{d-2s-\sigma}{\sigma}$. Then there exists a time $T=T(\lambda\|f\|_{{H}^s})>0$ and a unique solution
$$u\in C([0,T);{H}^s(\rd))\cap L_T^q({W}^{s,r}(\rd))$$ 
of the integral equation \eqref{1}, where  $r:=\frac{(p+1)d}{d+s(p-1)}$, $\frac{2}{q}:=d(\frac{1}{2}-\frac{1}{r})$.\\
Moreover, $u\in L^\gamma([0,T); L^\rho(\rd))$ for any admissible pairs $(\gamma,\rho)$. 
\end{theorem}
\begin{proof}
   Define $X=\{u\in L_T^\infty({H}^s(\rd))\cap L_T^q({W}^{s,r}(\rd)):
\|u\|_{{H}^s},\|u\|_{L_T^q(\dot{W}^{s,r})}\le M \}$ and for $u,v\in X$ set 
\[
d(u,v)=
\|u-v\|_{L_T^q(L^r)}
\]
and
\[
\mathcal{J}_f(u)(t)=\mathcal{J}(u)(t):=\lambda U_a(t)f-i\mu\int_0^tU_a(t-\tau)|u(\tau)|^pds.
\] Note that the only difference with the proof of Theorem \ref{dot hs} is in the definition of $X$ where we are imposing that $u\in L_T^\infty({H}^s(\rd))$ rather than $u\in L_T^\infty(\dot{H}^s(\rd))$. So to show that $\mathcal{J}$ is a contraction in $X$, we only need $\mathcal{J}(u)\in L_T^\infty({L}^2(\rd))$.  Now using Theorem \ref{stri}  and second conclusion of Lemma \ref{smth} 
we obtain 
\begin{eqnarray*}
    \|\mathcal{J}(u)\|_{ L_T^\infty(L^{2})}&\leq& 
    c\lambda\|f\|_2+cT^{\frac{d-2s}{4}(p_s-p)}\|u\|_{L_T^q(\dot{W}^{s,r})}^{p-1}\|u\|_{L_T^q(L^r)}
\end{eqnarray*}
then the result follows from Theorem \ref{dot hs}. 
\end{proof}

\begin{proof}[\textbf{Proof of Proposition \ref{lwp}}]
Part (1) is proved in Theorem \ref{hs exi}. For (2) let $f,g\in B_\rho(H^s)$ and $u,v$ be solutions to \eqref{0} with $u(0,\cdot)=\lambda f$ and $v(0,\cdot)=\lambda g$.   Proceeding as in \eqref{a1} we achieve
\begin{align*}
    \|\mathcal{J}_f(u)-\mathcal{J}_g(v)\|_{ L_T^\gamma(L^{\rho})}
&\le c \lambda\|f-g\|_{L^2}\\
&\qquad+ cT^{\frac{d-2s}{4}(p_s-p)}\left(\|u\|_{L_T^q(\dot{W}^{s,r})}^{p-1}+\|v\|_{L_T^q(\dot{W}^{s,r})}^{p-1}\right)\|u-v\|_{L_T^q(L^r)}\\
&\le c \lambda\|f-g\|_{H^s}+ 2cT^{\frac{d-2s}{4}(p_s-p)}M^{p-1}\|u-v\|_{L_T^q(L^r)}\\
&\le c \lambda\|f-g\|_{H^s}+ \tfrac{1}{2}\|u-v\|_{L_T^q(L^r)}. 
\end{align*}Since $\mathcal{J}_f(u)=u$ and $\mathcal{J}_f(v)=v$ we find \begin{align*}
    \|u-v\|_{L_T^q(L^r)}\le 2c \|u(0,\cdot)-v(0,\cdot)\|_{H^s}.
\end{align*}
    The proof 
of properties (3) to (5) are similar to \cite[Theorem 1.3]{ikeda2015some} and the references therein. Hence, we omit the details.
\end{proof}
\section{$H^s$-solution is a weak solution}
To show certain local strong solution cannot be extended globally in time (Theorem \ref{blups}), we shall need the fact that these solutions are weak solution. In this section we will prove this fact.

\begin{proposition}\label{st-weak}
Assume $s = 0, 1 $ or $s \in (0, \min(1, d/2))$ and $1 \le p\le p_0$. 
Let $T>0$.  If $u$ is an $H^s-$solution for  \eqref{0} on $[0, T),$ then $u$ is also a weak solution on $[0, T)$ in  the sense of Definition \ref{intdf} \eqref{intdf2}. 
\end{proposition}

\begin{proof}
The case $a=0,s=0$ was treated in \cite[Proposition 3.1]{ikeda2013small}. The general case is more involved in the presence of potential term. 
  Since $(2+\frac{4}{d},2+\frac{4}{d})$ is an admissible pair,  by Theorem \ref{hs exi} we have  $u\in L^{2+\frac{4}{d}}([0,T)\times\rd).$ 
  Thus we find $u$ is in $L_{loc}^p([0,T)\times\rd)$ as $p\le p_0<2+\frac{4}{d}$. 
We decompose  $$u=u_1+u_2$$ where $u_1(t)=\lambda U_a(t)f$ is the homogeneous part  and $u_2=u-u_1$ is the inhomogeneous one.
We claim that, for  $\psi\in C_c^2([0,T)\times\rd)$ and $f\in H^s$, we have \begin{align}\label{dgbs}
    \int_{[0,T)\times\rd}u_1(-i\partial_t\psi-\la\psi)dxdt
    =i\lambda\int_{\rd}f(x)\psi(0,x)dx.
\end{align}
In order to prove \eqref{dgbs}, we first assume that $f \in C_0^{\infty}(\mathbb R^d)$  and  put 
\[
I_1=-i\int_0^T\int_{\mathbb R^d}
u_1\partial_t\psi\,dx\,dt
\]
Since  $u_1\partial_t\psi
=
\partial_t(u_1\psi)-(\partial_tu_1)\psi$ and $\psi$ has compact support in $[0, T),$ we get 
\[
\begin{aligned}
\int_0^T u_1\partial_t\psi\,dt
&=[u_1\psi]_0^T
-\int_0^T(\partial_tu_1)\psi\,dt\\
& = -u_1(0,x)\psi(0,x)-\int_0^T(\partial_tu_1)\psi\,dt.
\end{aligned}
\]
Since $
u_1(0,x)=\lambda f(x),$ we get 
\[
I_1=
i \lambda\int_{\mathbb R^n}f(x)\psi(0,x)\,dx
+i\int_0^T\int_{\mathbb R^n}
(\partial_tu_1)\psi\,dx\,dt.
\]
Since $\psi$ is compactly supported, we may get 
\[
\int_{\mathbb R^d}u_1 \mathcal{L}_a\psi\,dx
=
\int_{\mathbb R^d}(\mathcal{L}_a u_1)\psi\,dx.
\]
Since $\mathcal{L}_au_1=i \partial_tu_1,$ we get 
\begin{eqnarray*}
    I_2 & = & -
\int_0^T\int_{\mathbb R^d}
(\mathcal{L}_a u_1)\psi\,dx\,dt\\
&= & -i\int_0^T\int_{\mathbb R^d}
(\partial_tu_1)\psi\,dx\,dt.
\end{eqnarray*}
By adding $I_1$ and $I_2,$ we get \eqref{dgbs}. Now by standard density argument, we get \eqref{dgbs} for all $f\in H^s.$  In view of this, it is enough to show 
\begin{align}\label{u_2}
    \int_{[0,T)\times\rd}u_2(-i\partial_t\psi-\la\psi)dxdt=\mu\int_{[0,T)\times\rd}|u|^p\psi dxdt
\end{align}
Let us split the LHS of \eqref{u_2} into two parts by setting: \[
-i\int_{[0,T)\times\rd}u_2\partial_t\psi=K_1,\qquad
-\int_{[0,T)\times\rd}u_2\la\psi=K_2\ .
\]
Take $\rho=p+1,\frac2q=\frac d2-\frac d\rho$ so that $(q,\rho)$ becomes an admissible pair. Then $u\in L_t^rL_x^\rho$, by density there exists sequence $\{u_k\}$ in $C_c^\infty([0,T)\times\rd)$ so that 
\begin{align}\label{da}
   \lim_{k\to\infty} \|u-u_k\|_{L_t^qL_x^\rho}=0 
\end{align}
We also introduce  an approximate function sequence $\{u_{2,k}\}_{k \in \mathbb N},$ whose component is given by 
\[
u_{2,k}=-i\mu\int_0^tU_a(t-\tau)|u_{k}(\tau)|^pd\tau.
\]
Note that $1-\frac{p+1}{q}=1-\frac {d(p+1)}4+\frac d2=\frac{d}{4}(1+\frac{4}{d}-p)=\frac{d}{4}(p_0-p)\ge0$ implying $q\ge p+1 $ and so by Lemma \ref{smth} and the fact that $\frac{\rho'(p-1)}{\rho-\rho'}=1$ we have
\begin{align}\label{ss}
    \|u_2-u_{2,k}\|_{L^\infty L_x^2}&=\|\mathcal{I}(u)-\mathcal{I}(u_{k})\|_{L^\infty L_x^2}\nonumber\\
    &\lesssim T^{1-\frac{p+1}{q}}(\|u\|^{p-1}_{L_t^qL_x^\rho}+\|u_k\|^{p-1}_{L_t^qL_x^\rho})\|u-u_k\|_{L_t^qL_x^\rho}\to0\text{ as }k\to\infty.
\end{align}
From Lemma \ref{smth} (taking $(\infty,2)$ as admissible pair  and using the facts $\dot W^{1,2}=\dot H^1$, $\dot W^{0,2}=L^2$)
we have 
\begin{align}
   \|u_{2,k}\|_{L^\infty H^1}=\|\mathcal{I}(u_{k})\|_{L^\infty H^1}\lesssim  T^{1-\frac{p+1}{q}}\|u_k\|_{L^\infty L^\infty}^p.
\end{align}
By \eqref{da}, \eqref{ss}, noting $u_{2,k}(0,x)=0$ and integration by parts, we have 
\begin{align}
    K_1&=-i\lim_{k\to\infty}\int_{[0,T)\times\rd}u_{2,k}\partial_t\psi
    =\lim_{k\to\infty}\int_{[0,T)\times\rd}(i\partial_tu_{2,k})\psi\nonumber\\
    &=\lim_{k\to\infty}\int_{[0,T)\times\rd}(\la u_{2,k}+\mu|u_k|^p)\psi\nonumber\\
    &=\lim_{k\to\infty}\int_{[0,T)\times\rd} u_{2,k}\la\psi+\mu\int_{[0,T)\times\rd}|u|^p\psi\nonumber\\
    &=-K_2+\mu\int_{[0,T)\times\rd}|u|^p\psi.
\end{align}This proves \eqref{u_2}.
    
\end{proof}

\section{Key estimates}
The next lemma states that if a weak solution exists, then certain weighted integrals of the real and imaginary parts of the initial data cannot be arbitrarily large. They must satisfy a specific upper bound. Indeed, it establishes necessary integral conditions on the initial data \(f\) for the existence of a weak solution. Thus it  will play a crucial role in establishing nonexistence of weak solutions.

In order to state this lemma we set some notations. We denote a ball of radius $R$  and center origin by 
$$B_R=\{x\in\rd:|x|\le R\}.$$
We choose  special cutoff  function $\phi \in C_c^{\infty}(\mathbb R^d)$ with $0\leq \phi \leq 1$ and satisfying
\[
\phi(x)= 
\begin{cases}
1,\quad |x| \le \frac12\\
0,\quad |x|\ge1
\end{cases}.
\] 
We denote its  dilation by 
\[\phi_R(x)=\phi\left(\frac{x}{R} \right)\]
and its $l-$th power by $\phi_R^l.$ 
\begin{lemma}\label{k1}
Assume that   $p>1+\frac{2}{d-2}$, $l\ge 2q:=2p/(p-1)$, $f\in L^1_{loc}(\rd)$ and $\phi_R$ be as above.   If  $u$ is a weak solution to \eqref{0} on $[0,T)$,  then  for $0<R^2<T$, we have 
\begin{eqnarray*}
-\lambda\int_{B_R}\im(f(x))\phi_R^l(x)dx\le C|\re(\mu)|^{-1/(p-1)}R^{d+2-2q}&\text{ for }\re(\mu)>0\\
\lambda\int_{B_R}\im(f(x))\phi_R^l(x)dx\le C|\re(\mu)|^{-1/(p-1)}R^{d+2-2q}&\text{ for }\re(\mu)<0\\
\lambda\int_{B_R}\re(f(x))\phi_R^l(x)dx\le C|\im(\mu)|^{-1/(p-1)}R^{d+2-2q}&\text{ for }\im(\mu)>0\\
-\lambda\int_{B_R}\re(f(x))\phi_R^l(x)dx\le C|\im(\mu)|^{-1/(p-1)}R^{d+2-2q}&\text{ for }\im(\mu)<0
\end{eqnarray*}where $C$ depends on $a, p,d$.
\end{lemma}
\begin{proof}We introduce $\eta \in C^\infty_0([0,\infty),[0,1])$ satisfying \[
\eta (t)
:= 
\begin{cases}
1,\quad 0\le t \le \frac12,\\
0,\quad t\ge1,
\end{cases}
\quad \text{and}\quad \eta_R(t)=\eta(\frac{t}{R^2}).
\]
Set $\psi_R(t,x)=\eta_R(t)\phi_R(x)$ (and $\psi=\eta\phi$) and
\[
I_R=\int_0^{R^2}\int_{B_R}|u(t,x)|^p\psi_R^l(t,x)dxdt,\qquad J_R=\int_{B_R}f(x)\phi_R^l(x)dx.
\]
Substituting  $\psi$ by $[\psi_{R}(t,x)]^l$ in \eqref{w}, we obtain 
\begin{equation}\label{10}
\mu I_R+i\lambda J_R=-i\int_0^{R^2}\int_{B_R}u\partial_t(\psi_R^l)dxdt +\int_0^{R^2}\int_{B_R}u[\Delta(\psi_R^l)-\frac{a}{|x|^2}\psi_R^l]dxdt.
\end{equation}
Taking real part throughout, we get
\begin{equation}\label{5}
\re(\mu)I_R-\lambda \im(J_R)=\int_0^{R^2}\int_{B_R}\im(u)\partial_t(\psi_R^l)dxdt +\int_0^{R^2}\int_{B_R}\re(u)[\Delta(\psi_R^l)-\frac{a}{|x|^2}\psi_R^l]dxdt.
\end{equation}
Now using $\partial_t\psi_R^l(t,x)=\frac{l}{R^2}\psi_R^{l-1}\partial_t\psi(\frac{t}{R^2},\frac{x}{R})$,
\begin{eqnarray*}
\Delta(\psi_R^l)&=&l(l-1)\psi_R^{l-2}|\nabla\psi_R|^2+l\psi_R^{l-1}\Delta\psi_R\\
&=&\frac{l(l-1)}{R^2}\psi_R^{l-2}|\nabla\psi\big(\frac{t}{R^2},\frac{x}{R}\big)|^2+\frac{l}{R^2}\psi_R^{l-1}\Delta\psi\big(\frac{t}{R^2},\frac{x}{R}\big)
\end{eqnarray*} and boundedness of $\psi_R,\partial_t\psi,\nabla\psi,\Delta\psi $,
  we obtain
\begin{eqnarray}\label{6}
|\partial_t \psi_R ^l(t,x)|+|\Delta\psi_R^l(t,x)|&\lesssim& R^{-2} \psi_R^{l-2}(t,x)\nonumber\\
&\lesssim& R^{-2} \psi_R^{\frac l p}(t,x)
\end{eqnarray}where in the last step we have used  $l\ge2$ and \[l\ge\frac{2p}{p-1} \Longleftrightarrow\frac{l}{p}\le l-2.\] 
Since  $0 \leq \psi_R \leq 1,$ we  have 
\begin{eqnarray}\label{8}
\frac{|a|}{|x|^2}\psi_R^l\lesssim|x|^{-2}\psi_R^{\frac{l}{p}}.
\end{eqnarray}
Using \eqref{5}, \eqref{6} and \eqref{8} we have 
\begin{eqnarray}\label{9}
|\text{RHS of } \eqref{5}|&\lesssim&\int_0^{R^2}\int_{B_R}|u||\partial_t(\psi_R^l)|+|u|(|\Delta(\psi_R^l)|+\frac{1}{|x|^2}\psi_R^l)dxdt\nonumber\\
&\lesssim&\int_0^{R^2}\int_{B_R}|u(t,x)|(R^{-2}+|x|^{-2})\psi_R^{\frac{l}{p}}dxdt\nonumber\\
&\lesssim&\int_0^{R^2}\int_{B_R}|u(t,x)||x|^{-2}\psi_R^{\frac{l}{p}}dxdt\nonumber\\
&\lesssim&\left(\int_0^{R^2}\int_{B_R}|u(t,x)|^p\psi_R^ldxdt\right)^{1/p}\left(\int_0^{R^2}\int_{B_R}|x|^{-2q}dxdt\right)^{1/q}\nonumber\\
&=&I_R^{1/p}\left({R^2}\int_{B_R}|x|^{-2q}dx\right)^{1/q}\nonumber\\
&\sim&I_R^{1/p}(R^{2-2q+d})^{1/q}=R^{(d+2)/q-2}I_R^{1/p}
\end{eqnarray}provided $2q<d,$ i.e.  $p>1+\frac{2}{d-2}$. \\
{\it Case $\re (\mu)>0$:}\\
Using \eqref{5} and \eqref{9} and the fact $$ab\le (\epsilon a)^p/p+(\epsilon^{-1}b)^q/q$$ for $\epsilon=(p\re(\mu))^{1/p}>0,$ $a=I_R^{1/p}$ we obtain 
\begin{eqnarray}
-\lambda \im(J_R)&\le& cR^{(d+2)/q-2}I_R^{1/p}-\re(\mu)I_R\nonumber\\
&\le& (p\re(\mu))^{-q/p}c^qR^{(d+2)-2q}/q+((p\re(\mu))^{1/p}I_R^{1/p})^p/p-\re(\mu)I_R\nonumber\\
&\le&c^q(\re(\mu))^{-1/(p-1)}R^{d+2-2q}/q+\re(\mu)I_R-\re(\mu)I_R\nonumber\\
&\le&c^q(\re(\mu))^{-1/(p-1)}R^{d+2-2q}/q\nonumber.
\end{eqnarray}
{\it Case $\re (\mu)<0$:}\\
Similarly using \eqref{5}, \eqref{9} and the fact $ab\le (\epsilon a)^p/p+(\epsilon^{-1}b)^q/q$ for  $\epsilon=(-p\re(\mu))^{1/p}>0$
\begin{eqnarray}
\lambda \im(J_R)&\le& cR^{(d+2)/q-2}I_R^{1/p}+\re(\mu)I_R\nonumber\\
&\le&c^q(-\re(\mu))^{-1/(p-1)}R^{d+2-2q}/q-\re(\mu)I_R+\re(\mu)I_R\nonumber\\
&\le&c^q(-\re(\mu))^{-1/(p-1)}R^{d+2-2q}/q\nonumber.
\end{eqnarray}
Taking imaginary part in \eqref{10} and proceeding as above the other two equalities follows.
\end{proof}
\begin{remark}The analogue of Lemma \ref{k1} is established in \cite[Lemma 3.1]{ikeda2015some} when $a=0$.
 In the presence of the Hardy potential, we  need assumption $p>1+\frac{2}{d-2}$ to control the singularity of the potential at the origin in space.
\end{remark}
In Lemma \ref{k1} we did not impose any condition on initial data $f$. In the next lemma we  assume an appropriate signed component of the initial data to have a singular lower bound near the origin.
This gives the size of the initial data parameter \(\lambda\) is bounded above by an explicit expression involving the singularity of the initial data \(f\), the nonlinearity exponent \(p\).  Specifically, we have

\begin{lemma}\label{k2}
Assume the hypothesis of Lemma \ref{k1} and let $f\in L_{loc}^1(\rd)$ satisfies
\begin{eqnarray}\label{11}
-\re(\mu)\im (f) \qquad\text{or}\qquad \im(\mu)\re(f)\gtrsim|x|^{-\beta}\chi_{B_1}
\end{eqnarray}
 with 
 $\beta<d$.
  Then
\begin{equation}
\lambda\le cR^{\beta+2-2q}\left(\int_{|x|\le 1/R}|x|^{-\beta}\phi^l(x)dx\right)^{-1}\times\begin{cases}
|\re(\mu)|^{\frac{p-2}{p-1}}\text{ if }\re(\mu)\neq0\\
|\im(\mu)|^{\frac{p-2}{p-1}}\text{ if }\im(\mu)\neq0
\end{cases}
\end{equation}where $c$ as in Lemma \ref{k1}.
\end{lemma}
\begin{proof} 
Consider the case $-\re(\mu)\im (f)\gtrsim|x|^{-\beta}\chi_{B_1}$ with $\re(\mu)>0$. Then by Lemma \ref{k1}, we have 
\begin{equation*}
-\lambda\int_{B_R}\im(f(x))\phi_R^l(x)dx\le c|\re(\mu)|^{-1/(p-1)}R^{d+2-2q}.
\end{equation*} Therefore, we have 
\begin{eqnarray*}
\lambda(\re(\mu))^{-1}\int_{B_1}|x|^{-\beta}\phi_R^l(x)dx\le c|\re(\mu)|^{-1/(p-1)}R^{d+2-2q}.
\end{eqnarray*}But
$\int_{B_1}|x|^{-\beta}\phi_R^l(x)dx=\int_{B_1}|x|^{-\beta}\phi^l(\frac{x}{R})dx=R^{d-\beta}\int_{B_{1/R}}|x|^{-\beta}\phi^l(x)dx.$
 Thus, we have 
\[
\lambda\int_{B_{1/R}}|x|^{-\beta}\phi^l(x)dx\le c|\re(\mu)|^{1-1/(p-1)}R^{\beta+2-2q}
\]this proves the first  case. The other cases follows similarly. 
\end{proof}

Using the above lemma, we find the following estimate on maximum lifespan of solution with certain initial data.
\begin{proposition}\label{lsl}
Assume $p>1+\frac{2}{d-2}$, $\mu\in\C\setminus\{0\}$, $f\in L_{loc}^1(\rd)$ satisfies \eqref{11} with $\beta<\min(d,\frac{2}{p-1})$ and $u$ be a weak solution to \eqref{0} on $[0,T_m)$. Then there exists $\lambda_0>0$ such that if $\lambda>\lambda_0$, then $$T_m(\lambda)\le c\lambda^{-1/\kappa} $$ with $\kappa=\frac{1}{p-1}-\frac{\beta}{2}$.
\end{proposition}
\begin{proof}
Consider the case $\re(\mu)>0$. By Lemma \ref{k2} for any $l\ge q$ and $R$ so that $0<R^2<T_m$ one has
\begin{equation}
\lambda\le cR^{\beta+2-2q}|\re(\mu)|^{\frac{p-2}{p-1}}L_R^{-1}
\end{equation}where $L_R=\int_{|x|\le 1/R}|x|^{-\beta}\phi^l(x)dx$. 

{\it Claim:}  There exists $\lambda_0>0$ such that if $\lambda>\lambda_0$, then $T_m(\lambda)\le4$.\\
 If not, then $T_m(\lambda_j)>4$ for some sequence $\lambda_j\to\infty$ as $j\to\infty$.   Now with $R=2$,
\begin{equation}
\lambda_j\le c2^{\beta+2-2q}|\re(\mu)|^{\frac{p-2}{p-1}}L_2^{-1}.
\end{equation}
Note that for $\beta<d$, $L_2=\int_{|x|\le 1/2}|x|^{-\beta}dx\sim\int_0^{1/2}r^{-\beta+d-1}=:c_1\in(0,\infty)$. Thus \[\lambda_j\le cc_1^{-1}2^{\beta+2-2q}|\re(\mu)|^{\frac{p-2}{p-1}}\]which contradicts $\lambda_j\to\infty$.

Let $\lambda>\lambda_0$ and $0<R^2<T_m(\lambda)\le4$.  Then
\[
\lambda\le cR^{\beta+2-2q}|\re(\mu)|^{\frac{p-2}{p-1}}L_R^{-1}\le cR^{\beta+2-2q}|\re(\mu)|^{\frac{p-2}{p-1}}L_2^{-1}
\]
as $L_R>L_2$ for $0<R<2$. Note that $\beta<2/(p-1)$ implies $\beta+2-2q<0$. Thus with $\kappa:=q-\frac{\beta+2}{2}=\frac{1}{p-1}-\frac{\beta}{2}>0$ we have
\[
\lambda\le  c_2R^{\beta+2-2q}\Longleftrightarrow R^2<c_3\lambda^{-1/\kappa}
\]for any $R^2\in\big(0,T_m(\lambda)\big)$. This implies $T_m(\lambda)\le c_3\lambda^{-1/\kappa}$.
\end{proof}



\section{Nonexistence of nontrivial weak solution}
\begin{theorem}\label{n:ex0}
Let $p>1+\frac{2}{d-2}$ and $f\in L_{loc}^1(\rd)$ satisfies \begin{eqnarray*}
-\re(\mu)\im (f) \qquad\text{or}\qquad \im(\mu)\re(f)\gtrsim|x|^{-\beta}\chi_{B_1}
\end{eqnarray*}
 with $\beta\in(\frac{2}{p-1},d)$,  then \eqref{0} has no local nontrivial weak solution unless $\lambda=0$.
\end{theorem}
\begin{proof} 
Let $f$ satisfies  the case $-\re(\mu)\im (f) \ge|x|^{-\beta}\chi_{B_1}$ and there exists a weak solution to \eqref{0} in $[0,T)$.  Then by Lemma \ref{k1}  for any $R\in(0,T)$ we have 
\begin{eqnarray*}
R^{d+2-2q}&\gtrsim&\lambda\int_{B_R}\im(f(x))\phi_R^l(x)dx,\\
&\gtrsim&\lambda\int_{B_R}|x|^{-\beta}\phi^l(\frac{x}{R})dx\\
&=&\lambda R^{-\beta+d}\int_{B_1}|y|^{-\beta}\phi^l(y)dy\gtrsim \lambda R^{d-\beta}
\end{eqnarray*}(the term $|\re(\mu)|^{-1/(p-1)}$ is absorbed in constant) which implies $\lambda\lesssim  R^{\beta-2/(p-1)}$. Since $\beta>2/(p-1)$,  letting $R\to0$ we have a contradiction unless $\lambda=0$. Proof for the other case is similar.
\end{proof}

\begin{theorem}\label{n:ex1}
Let $p>1+\frac{2}{d-2}$ and $f\in L_{loc}^1(\rd)$ satisfies \begin{eqnarray*}
-\re(\mu)\im (f) \qquad\text{or}\qquad \im(\mu)\re(f)\gtrsim|x|^{-\beta}\chi_{B_1^c}
\end{eqnarray*} with $\beta<\min(d,\frac{2}{p-1})$,  then \eqref{0} has no global nontrivial weak solution.
\end{theorem}
\begin{proof}
Let $f$ satisfies the case  $-\re(\mu)\im (f) \ge|x|^{-\beta}\chi_{B_1}^c$ and there exists a weak solution to \eqref{0} in $[0,\infty)$  and $R>1$. Then by Lemma \ref{k1} for any $R\in(1,\infty)$ we have
\begin{eqnarray*}
R^{d+2-2q}&\gtrsim&\lambda\int_{B_R}\im(f(x))\phi_R^l(x)dx\\
&\gtrsim&\lambda\int_{B_R\setminus B_1}|x|^{-\beta}\phi^l(\frac{x}{R})dx\\
&=&\lambda R^{-\beta+d}\int_{B_1\setminus B_{1/R}}|y|^{-\beta}\phi^l(y)dy\gtrsim\lambda R^{d-\beta}(1-R^{\beta-d})
\end{eqnarray*}which implies $\lambda( 1-R^{\beta-d})\lesssim  R^{\beta-2/(p-1)}$. Since $\beta<2/(p-1)$, letting $R\to\infty$ we have a contradiction 
unless $\lambda=0$. Proof for the other case is similar.
\end{proof}

\begin{corollary}
There exists an initial data $f \in L^2(\rd)$ such that the problem \eqref{0} with $u(0) = f$ has no 
\begin{enumerate}
\item local weak solution for  $p>p_0$, $d\ge4$ or for $p>1+\frac{2}{d-2}$,  $1\le d\le3$ (for $d=1,2$ one has to impose $a=0$). 
\label{neB}
\item global weak solution for $1+\frac{2}{d-2}<p<p_0:=1+\frac{4}{d}$, $d\geq5$.\label{neA}\end{enumerate}
\end{corollary}

\section{Proof of Main Theorems}

\begin{proof}[{\bf Proof of Theorem \ref{blups}}]Let $u$ be a $H^s$ solution to \eqref{0}, then
by Proposition \ref{st-weak}, $u$ is a weak solution. Now by $p<p_s$ and $\beta<d/2-s$ we have $\beta<\min(d/2,2/(p-1))$. Then the result follows from Proposition \ref{lsl} and the {blow-up alternative} in Proposition \ref{lwp}.
\end{proof}

\begin{proof}[{\bf Proof of Theorem \ref{mbup}}]
   This direct consequence of  Theorem \ref{n:ex1}.
\end{proof}

\begin{proof}[{\bf Proof of Theorem \ref{n:ex}}]
By $p>p_s$ we have that $2/(p-1)<d/2-s<d$ if $-d/2<s$. Then apply Theorem \ref{n:ex0}.
\end{proof}

\noindent
{\textbf{Acknowledgement}:} S.~H.  is thankful to DST--INSPIRE  (DST/INSPIRE/04/2022/001457). D.~G.~B. is grateful to an ANRF-MATRICS Grant ANRF/ARGM/2025/000580/MTR.
\bibliographystyle{siam}
\bibliography{ref}
\end{document}